\documentclass[12pt]{article}

\usepackage[T1]{fontenc}
\usepackage{lmodern}
\usepackage[margin=1in]{geometry}
\usepackage{amsmath,amssymb,amsthm,mathtools}
\usepackage{booktabs,microtype}
\usepackage[hidelinks]{hyperref}
\usepackage{mathrsfs}

\newtheorem{theorem}{Theorem}[section]
\newtheorem{proposition}[theorem]{Proposition}
\newtheorem{lemma}[theorem]{Lemma}

\theoremstyle{definition}

\theoremstyle{remark}

\numberwithin{equation}{section}

\newcommand{\Q}{\mathbb Q}

\title{The class number of
  \texorpdfstring{$\Q(\zeta_{512})^+$}{the real cyclotomic field of conductor 512}}
\author{%
  Jon Grantham and Michael J.~Smith\\[0.35em]
  {\normalsize Institute for Defense Analyses, Center for Computing Sciences}\\
  {\normalsize 17100 Science Drive, Bowie, Maryland 20715, USA}\\[0.2em]
  {\normalsize
    \href{mailto:grantham@super.org}{\nolinkurl{grantham@super.org}}\qquad
    \href{mailto:mjsmi36@super.org}{\nolinkurl{mjsmi36@super.org}}%
  }%
}
\date{\today}

\begin{document}
\maketitle

\begin{abstract}
We prove unconditionally that the field $\mathbb{Q}(\zeta_{512})^+$ has class number $1$. We do this by introducing a new technique to compute the class number of totally real fields. We use an identity due to Friedman to obtain a lower bound on the regulator, and thus an upper bound on the class number. We use a result of Fukuda and Komatsu to exclude all primes less than this bound from dividing the class number.
\end{abstract}

\section{Introduction and history}
\label{sec:introduction}

Consider the maximal totally real subfield of the cyclotomic field $\mathbb{Q}(\zeta_n)$, denoted by
$\mathbb{Q}(\zeta_n)^{+}$. It is equal to
$\mathbb{Q}(\zeta_n+{\zeta_n}^{-1})$. Consider $h(\mathbb{Q}(\zeta_n)^+)$, its class number. 

Weber \cite{W86} showed that this class number is always odd when $n=2^m$. The question of whether the class number is $1$ for all $m\ge 0$ is known as the Weber Class Number Problem. We use a modification of the notation introduced by Cerri \cite{C00}, and write $\mathbb{Q}_{[k]}=\mathbb{Q}(\zeta_{2^{k+2}}+\zeta_{2^{k+2}}^{-1})$. Thus $[\mathbb{Q}_{[k]}:\mathbb{Q}]=2^k$. We call this set of fields the {\it Weber tower}.

The fact that $h(\mathbb{Q}_{[0]})=1$ follows from the Euclideanity of its ring of integers, which is traditionally (though perhaps apocryphally) attributed to Euclid. For $h(\mathbb{Q}_{[1]})=1$, the Euclideanity of $\mathbb{Z}[\sqrt{2}]$, its ring of integers, was established by Wantzel \cite{W48}, according to Lemmermeyer \cite{Le95}. 

Cohn \cite{cohn} attributes $h(\mathbb{Q}_{[2]})=1$ to Weber \cite{weber}. Weber calculated the Minkowski bound and then used tables of Reuschle \cite{reuschle} to show that all ideals of norm below this bound were principal.
To prove that $h(\mathbb{Q}_{[3]})=1$, it suffices to check ideals of norm up to $111$. Cohn says that Weber thought Reuschle's tables only went up to $100$ instead of $1000$, so he failed to prove that the
class number was $1$. Cohn, apparently a more careful reader, was able to prove the result more than $60$ years after it
should have been proven.

Bauer \cite{B69} reported that $h(\mathbb{Q}_{[4]})=1$, but did not provide details of his technique. Masley \cite{Ma78} showed that $h(\mathbb{Q}_{[4]})\le 2$ using Odlyzko's discriminant bounds; class number $1$ then follows from Weber's parity theorem.

The root discriminant of $\mathbb{Q}_{[5]}$ is too large to apply Odlyzko's bounds directly. Van der Linden \cite{L82}, however, explicitly includes contributions from the ramified prime ideal above $2$ to show that $h(\mathbb{Q}_{[5]})=1$. He also shows $h(\mathbb{Q}_{[6]})=1$ under the generalized Riemann hypothesis (GRH).
Miller \cite{M14} extends these techniques to unramified principal prime ideals to show that $h(\mathbb{Q}_{[6]})=1$. Under GRH, he is able to show that $h(\mathbb{Q}_{[7]})=1$.

We prove the following unconditional theorem.
\begin{theorem}\label{thm:main}
Let $\mathbb{Q}_{[7]}=\mathbb{Q}(\zeta_{512})^+$, the degree-$128$ field in the Weber tower. Then $h(\mathbb{Q}_{[7]})=1$.
\end{theorem}

The outline of the proof is as follows. In Section \ref{sec:hR}, we use the analytic class number formula to express the product of the class number and the regulator in terms of the residue of the Dedekind zeta function at $1$. We give bounds for that product. Then, in Section \ref{sec:upper-bound}, we use a regulator identity due to Friedman \cite[Theorem~A]{F89} to give a lower bound on the regulator. That implies that the class number is less than $10^9$. We use Corollary 1.2 of Fukuda and Komatsu \cite{FK11} which shows that no prime factor less than that bound can divide the class number.

In Section \ref{sec:related-work}, we discuss the applicability of our method to other maximal real cyclotomic fields. In Appendix \ref{app:weight-function}, we repair Friedman's argument about the derivative of his weight function. In Appendix \ref{app:verification}, we give details of the computation.

\section{Computation of \texorpdfstring{$hR$}{hR}}
\label{sec:hR}

For a field $K$ with $n=[K:\mathbb{Q}]$, discriminant $D$, let $R_K$ be the regulator of $K$. Let $h_K$ be the class number of $K$, $\zeta_K(s)$ the Dedekind zeta function of $K$, and $r_K=\operatorname{Res}_{s=1}\zeta_K(s)$. For a totally real field, the analytic class number formula (see Washington \cite{Wa97}) gives
$$r_K=\frac{2^nh_KR_K}{2\sqrt{D}},$$
and thus
$$h_KR_K=\frac{\sqrt{D}}{2^{n-1}}r_K.$$

Let $K=\mathbb{Q}_{[7]}$. We have $n=128$, and $D=2^{1023}$. There are $127$ non-trivial even Dirichlet characters $\chi$ modulo $512$. For each, let $\chi^{*}$ be the primitive character inducing $\chi$. We compute $r_K$ which is equal to the product of the $127$ values $L(1,\chi^{*})$. We use rigorous interval arithmetic to show that $r_K<0.142$. Combining these, we get that $h_KR_K<7.92\times 10^{114}$.

Thus the lower bound on $R_K$ we obtain in the next section will give an upper bound on $h_K$.

\section{An upper bound for the class number}
\label{sec:upper-bound}

\subsection{Friedman's regulator identity}
\label{subsec:friedman}

Theorem A of Friedman \cite{F89} expresses the regulator in terms of a sum over principal ideals and a sum over ideals in the class of the different. For a nonzero ideal $\mathfrak{a}$, the norm $N(\mathfrak{a})$ is the index $[\mathcal{O}_K:\mathfrak{a}]$. Friedman assigns a real weight to each ideal, which is a function of the square of the norm divided by the discriminant. Only $2$ ramifies in $K$, so the different is a power of the unique prime ideal above $2$, which is generated by $\zeta_{512}+\zeta_{512}^{-1}$. The different is therefore principal. The two sums in Friedman's formula thus coincide, and we use the fact that there are two roots of unity to obtain the simplified form of Friedman's identity
\[
  R_K
  =4\sum_{\substack{0\ne\mathfrak a\subseteq\mathcal O_K\\
                    \mathfrak a\text{ principal}}}
  g\!\left(\frac{(N\mathfrak a)^2}D\right).
  \]
  
 Let $\Gamma$ be the gamma function. For a totally real field of degree $n$, Friedman's weight function is

\[
  g_n(x)=\frac{1}{2^n\,2\pi i}
  \int_{c-i\infty}^{c+i\infty}
  (\pi^n x)^{-z}(4z-1)\Gamma(z)^n\,dz,
  \qquad x>0,\quad c>0.
  \]

We use $g=g_{128}$. Theorem~\ref{thm:a1}, proved by specializing and correcting Friedman’s argument \cite[Theorem 2]{F07}, shows that $g$ is negative for small values of $x$, crosses zero once, and is positive after that. We have that $g((N\mathfrak a)^2/D)>0$ for ideals with norm at least $2^{20}$. Therefore, all ideals with negative weight have norm less than that. A valid lower bound for the regulator can thus sum $g$ over all ideals with negative $g$ and add the positive contributions from explicitly-computed principal prime ideals and their products. 

\subsection{Principal prime ideals}
\label{subsec:principal-primes}

We search for principal prime ideals by constructing low-weight elements in the field, that is ones whose coefficients in a given basis are mostly $0$. We look for algebraic integers of absolute norm equal to an odd prime $p$, which ensures that $p$ splits completely, so not only have we identified a principal ideal of norm $p$, but we have identified $128$ of them, including its Galois conjugates. Along with other principal prime ideals, this can be used to form more principal ideals. By contrast, a non-ramified prime with residue degree $f>1$ produces $128/f$ prime ideals of norm $p^f$.

Let $\zeta=\zeta_{512}$. We can use the integral basis
\[
  b_0=1,\qquad b_j=\zeta^j+\zeta^{-j}
  \quad(1\le j\le127).
  \]

Alternatively, following Miller \cite{M14}, we can define the basis
 \[
  c_k=\sum_{j=0}^{k}b_j
  \qquad(0\le k\le127).
  \]

It turns out it is useful to search sparse elements in both bases to find principal prime ideals of small norm. Miller finds norm relations which yield generators for the ten smallest split primes this way. Although the prime ideals themselves have negative $g$ values, their products will have positive contributions. He also constructs a generator for a prime of norm $1142783$.

We also have the contribution from the norm-$2$ prime ideal generated by $\zeta+\zeta^{-1}$, which is the unique prime ideal lying above the ramified prime $2$. It similarly has a negative $g$ value, but powers of it and products with other principal primes can give a positive contribution.

We can also make use of principal ideals with composite norm. Assume all but one prime factor of the norm corresponds to an ideal known to be principal. If that missing prime norm occurs with exponent one, we can find a generator for it by dividing the generator of the composite-norm ideal by Galois conjugates of the generators of those principal ideals. We don't, however, need to construct the generators explicitly.

When we have not shown that a particular prime ideal with small norm is principal, we can look for sparse elements in that ideal where the target prime occurs to exponent one in the norm. 
For the completely split prime $p$ that the ideal lies over, we choose a root $r$ of the minimal polynomial of $b_1$ modulo $p$. For the rest of the $b_k$, we can write them in
  terms of $r$ mod $p$. Then if we have a sum of $b_k$ where the sum of the corresponding residues is $0$, it must be divisible by the prime ideal $(p,b_1-r)$ above $p$.

We use the above techniques to show that $15{,}900$ primes below $1.2\times 10^8$ split completely into principal ideals.

\subsection{Evaluation of the regulator bound}
\label{subsec:regulator-bound}

In this subsection we establish the following
\begin{proposition}
The class number of $K$ satisfies $h_{K}<10^9$.
\end{proposition}

Let $S$ be the set of $15{,}900$ primes. Let $\mathscr{M}$ be the set of products of powers of the prime ideals over the primes in $S$, along with the prime over $2$. The set $\mathscr{M}$ includes the unit ideal. All of the ideals in $\mathscr{M}$ are known to be principal. We first bound the negative contributions of principal ideals not in $\mathscr{M}$, then evaluate the weighted sum over the ideals in $\mathscr{M}$.

Let $T=2^{20}$. We have that $g(N^2/D)>0$ for $N\ge T$. Also, from Appendix \ref{app:weight-function}, we have that $g$ is strictly increasing while it is negative. So for norms at least $8192$, we can bound the negative contribution from each ideal by $g(8192^2/D)>-2\times 10^{88}$.

Note that all prime ideals of norm less than $8192$ (the possible norms are $2$, $3583$, $5119$, $6143$, $7681$, and $8191$) are in the generators of $\mathscr{M}$. Therefore a count of omitted negative ideals need only consider those with norms in $[8192,T]$. The square of the smallest odd prime norm is greater than $T$, so each principal ideal with norm in that region is divisible by at most one prime ideal with odd norm. Therefore, it is either a power of the prime over $2$ or a (possibly trivial) power of the prime over $2$ multiplied by a prime ideal with odd norm. There are at most $128$ prime ideals over any odd prime, so the number of omitted ideals of a given norm below $T$ is at most $128$, and the total number of omitted principal ideals of norm less than $T$ is less than $128T$. Therefore the omitted negative contribution is bounded by
$$(128)(2^{20})(-2\times 10^{88})>-3\times 10^{96}.$$

Now we get a lower bound on the contributions from ideals in $\mathscr{M}$. Let 
\[
  E(z)=\sum_{\mathfrak a\in\mathscr M}(N\mathfrak a)^{-2z}
  =\frac{1}{1-2^{-2z}}
   \prod_{p\in S}(1-p^{-2z})^{-128},
  \qquad \Re z>0.
  \]

Define $G_M=\sum_{\mathfrak a\in\mathscr M}
   g\!\left(\frac{(N\mathfrak a)^2}{D}\right)$.
  
We substitute in the formula for $g$ and interchange the sum and integral. We can do this because $E(c)<\infty$ and because we know the integral defining $g$ is absolutely convergent due to the decay in the gamma factor. Then accounting for symmetry, for a given $c>0$, we get

  $$G_M=\frac{1}{2^{128}\pi}\Re\int_0^\infty
   (\pi^{128}/D)^{-z}(4z-1)\Gamma(z)^{128}E(z)\,dt,
  \qquad z=c+it.$$

We obtain $G_M>1.981\times 10^{105}$. Details are in Appendix \ref{app:verification}.

Thus $R_K>4(1.981\times 10^{105}-3\times 10^{96})>7.92\times 10^{105}$. Combined with the bound from the analytic class number formula, this gives $h_K<10^9$.

Corollary 1.2 of \cite{FK11} rules out every possible prime divisor of $h_K$, so we have concluded the proof of Theorem \ref{thm:main}.

\section{Related work}
\label{sec:related-work}

The technique of using Friedman's formula for the regulator can of course be used to determine the class number of other maximal real cyclotomic fields. In a manuscript that we are preparing, as of this writing, we have checked or determined the class number of every such field with degree less than $128$ or degree less than $512$ with Galois group of exponent up to $32$. For the latter we use the norm-relations techniques of Biasse, Fieker, Hofmann, and Page \cite{BFHP}.

Friedman's formula does not appear to give a sufficiently small bound to resolve the class number of $\mathbb{Q}_{[8]}$ with principal-ideal inputs within reach of a reasonable calculation.

\section*{AI Disclosure}
OpenAI Codex was used for mathematical arguments, computational work, and guiding the preparation of this
  manuscript, which was written by the authors. The authors reviewed the AI-assisted material and take responsibility for the entire content of this manuscript. Google Gemini and Anthropic Claude were used for additional mathematical review and independent computational checks.

\appendix
\section{Behavior of the weight function}
\label{app:weight-function}

Friedman's Theorem 2 \cite{F07} characterizes the zeroes of the weight function $g$ and its derivatives. Unfortunately, there is a normalization error in the proof. We prove, instead, a theorem that provides the results we need in this paper. We specialize his argument to totally real fields and correct it.

\begin{theorem}\label{thm:a1}
For every integer $n\ge 2$, the function $g_n$ has exactly one zero in $(0,\infty)$. It is strictly increasing up to a single maximum, strictly decreases thereafter, and tends to zero as $x\to\infty$.
\end{theorem}

We want to show that $g_n$ is real analytic. By Stirling's formula, the integrand decays exponentially as we move away from the real line. Therefore, the integral converges uniformly in a complex neighborhood of each point on the
  positive real line. Thus $g_n$ is real analytic.
  
  For $z=c+it$ with $c>0$ fixed, the absolute value of the term containing $x$ is $\operatorname{O}(x^{-c})$, and therefore $g_n(x)\to 0$ as $x\to \infty$.
  
We move the line of integration to $c=-1/4$. Now the term containing $x$ is $\operatorname{O}(x^{1/4})$, which tends to $0$, but we need to add the contribution of the pole at $z=0$. The order-$n$ pole arises from the $n$th power of the gamma function and gives 
$$g_n(x)\sim-\frac{(\log(1/x))^{n-1}}{2^n(n-1)!}\qquad x\to0^+.$$

We show that $g_n$ is positive somewhere by showing its integral over the positive reals is positive. By Mellin inversion, we have
$$\int_0^\infty g_n(x)\,dx=\frac{3}{2^n\pi^n}>0.$$ Thus $g_n(x)$ has at least one zero.

\subsection{Sign changes of the derivative}

Next, we wish to show that $g_n'(x)$ has at most one sign change. We do so by relating it to a convolution of functions, where we can show that the convolution has at most one sign change. Define the convolution $(a\ast b)(t)=\int_{\mathbb R}a(t-u)b(u)\,du$.
Let $J(t)=\exp(-e^{-t})$, and let $\phi$ be the $(n-1)$-fold convolution of $J$, $J^{\ast(n-1)}$.

Let $H(t)=e^{-t}J(t)=e^{-t}\exp(-e^{-t})$. To see that $H$ is bounded and integrable, use the substitution $u=e^{-t}$. Then $H(t)=ue^{-u}$. For $u>0$, $ue^{-u}\le\frac 1e$, achieved at $u=1$. Then to see that it is
  integrable, we write 
  \[
  \int_{-\infty}^{\infty}H(t)\,dt
  =\int_0^\infty u e^{-u}\frac{du}{u}
  =\int_0^\infty e^{-u}\,du
  =1.
  \]
  
  We observe that $H$ convolved with itself is also bounded by $\frac 1e$:
  \[
  (H\ast H)(t)
  =\int_{\mathbb R}H(t-u)H(u)\,du
  \le\frac1e\int_{\mathbb R}H(u)\,du
  =\frac1e.
  \]
  The integral of $H\ast H$ is also $1$. We see by induction that repeated convolutions are also bounded by $\frac 1e$ and have integral $1$.
  
  Now we transfer this bound to $J$. We see that $(H\ast H)(t)=e^{-t}(J\ast J)(t)$. Therefore, $\phi(t)=e^tH^{\ast(n-1)}(t)$, which is bounded by $e^{t-1}$.
  
We let $ \psi(t)=(4e^{-t}-5)H(t)$. Because $H(t)>0$, $\psi$ has the same sign as $4e^{-t}-5$, which changes sign exactly once. We will establish the following identity: 
  \[
  g_n'(\pi^{-n}e^{-t})
  =-\frac{\pi^n e^t}{2^n}(\phi\ast\psi)(t).
  \]

Let $v=e^{-u}$. For fixed $t$, we have
\[
  \begin{aligned}
  \int_{\mathbb R}|\phi(t-u)\psi(u)|\,du
  &\le e^{t-1}\int_{\mathbb R}e^{-u}|\psi(u)|\,du\\
  &=e^{t-1}\int_0^\infty v|4v-5|e^{-v}\,dv\\
  &\le e^{t-1}\int_0^\infty(4v^2+5v)e^{-v}\,dv
  =13e^{t-1}.
  \end{aligned}
  \]
This shows absolute convergence of $\phi\ast\psi$. We have that $\phi$ and $\phi\ast\psi$ are continuous by dominated convergence.

The two sided Laplace transform of a function $f$ is $\mathcal L f(z)=\int_{\mathbb R}e^{-zt}f(t)\,dt$ whenever this integral converges absolutely. Substituting $u=e^{-t}$ gives $\mathcal L J(z)=\Gamma(z)$ for $\Re z>0$.

Applying Tonelli's theorem and the convolution-to-product rule gives
$$  \mathcal L\phi(z)=\Gamma(z)^{n-1},  \qquad \Re z>0.$$

Similarly,
$$  \mathcal L\psi(z)=4\Gamma(z+2)-5\Gamma(z+1)=(4z-1)\Gamma(z+1).$$
We use the convolution-to-product rule again to obtain $\mathcal L(\psi\ast\phi)$.

Then we differentiate the integral defining $g_n$ and apply the inverse Laplace transform to give the identity above. This identity corrects a normalization error on page 127 of Friedman's paper \cite{F07} in the convolution assertion following (3.10), which omits the factors arising from differentiation and change of variable.

We want to show that convolution with $\phi$ preserves the property of having at most one sign change. We do so by proving the concavity of $\log(\phi)$, which is captured by the determinant inequality
\[
  \det\bigl(\phi(s_i-t_j)\bigr)_{i,j=1}^{2}\ge0
  \qquad(s_1<s_2,\quad t_1<t_2).
  \]
This represents the fact that the function $\frac{\phi(s-t_2)}{\phi(s-t_1)}$ is nondecreasing for fixed $t_1<t_2$. We first prove the property for $J$, and then show that it is preserved by convolution.

Let $F=\log J$. Then $F(t)=F''(t)=-e^{-t}$, which is negative, so $F'$ is a decreasing function, and therefore $F$ is concave. Thus $F(s_1-t_1)-F(s_1-t_2)\ge F(s_2-t_1)-F(s_2-t_2)$, and exponentiating gives the determinant inequality.

Let $a$ and $b$ be nonnegative functions, with finite convolutions, satisfying the determinant inequality. We have that
\[
  (a\ast b)(s_i-t_j)
  =\int_{\mathbb R}a(s_i-u)b(u-t_j)\,du.
  \]
Then the $2\times 2$ determinant can be expressed as a double integral. 

\[
  \begin{aligned}
  &\det\bigl((a\ast b)(s_i-t_j)\bigr)_{i,j=1}^{2}\\
  &\quad=
  \iint_{u_1<u_2}
  \det\bigl(a(s_i-u_j)\bigr)_{i,j=1}^{2}
  \det\bigl(b(u_i-t_j)\bigr)_{i,j=1}^{2}
  \,du_1\,du_2
  \ge0.
  \end{aligned}
  \]

Because the integrand is a product of two determinants satisfying the inequality, the integrand is nonnegative. Using induction, we see that $\phi$ satisfies the determinant inequality.

Let $v=-\psi$. It also has a single sign change at $u_0=\log(4/5)$, but from negative to positive.

Consider the normalized convolution
  \[
  \frac{(\phi\ast v)(t)}{\phi(t-u_0)}
  =\int_{\mathbb R}
  \frac{\phi(t-u)}{\phi(t-u_0)}v(u)\,du.
  \]
Because $\phi$ is strictly positive, this quotient has the same sign as the convolution. For $t_1<t_2$, we use the determinant inequality to show that the quotient inside the integral, as a function of $t$, is nondecreasing for $u>u_0$ and nonincreasing for $u<u_0$. Since $v$ is positive for $u>u_0$ and negative for $u<u_0$, the integrand is nondecreasing for all $u$.

The integral itself is therefore nondecreasing, so can change sign at most once.  The same is therefore true of the unnormalized convolution $\phi\ast v$, and thus $\phi\ast\psi$ can also have at most one sign change. Finally, we establish at most one sign change for $g_n'$ by our earlier identity.

We conclude this appendix with the proof of Theorem \ref{thm:a1}. Because the integral over all positive reals of $g_n$ is positive, there is a $b$ with $g_n(b)>0$. Choose $a<b$ with $g_n(a)<0$, by the asymptotic behavior of $g_n$ near $0$. By the mean value theorem, $g_n'$ is positive somewhere on the interval $(a,b)$. Because $g_n(x)\to 0$ as $x\to\infty$, there is a $c>b$ with $g_n(c)<g_n(b)$, giving a larger value where $g_n'$ is negative. Therefore, $g_n$ has a maximum, and that maximum is unique because of the single sign change of the derivative, and analyticity rules out a flat curve at the maximum.

Before the maximum, $g_n$ is strictly increasing and goes from negative to positive. Past the maximum, it is strictly decreasing with limit $0$. Therefore it has exactly one zero, and Theorem \ref{thm:a1} is proven.

\section{Computational data and verification}
\label{app:verification}

The prime lists, principality certificates, and code are available at \url{https://github.com/31and8191/weber512/}. The analytic bound uses $15{,}900$ completely split rational primes up to $1.2\times 10^8$ and the ramified prime above $2$.

For each principality certificate, we express the generator of the ideal used in the certificate in terms of one of the bases, either $b_j$ or $c_j$. We record its norm, and the norm's prime factorization. A PARI \cite{PG24} computation checks the norm computation and verifies the prime factorization.

While nonsplit primes would not contribute much to the Friedman bound, it is sometimes useful to know that they are principal when using principal composite ideals to prove that other prime ideals are principal. We have the following lemma.

\begin{lemma}
Every prime ideal of $K=\mathbb{Q}_{[7]}$ above an odd rational prime $p$ that does not split completely in $K$ is principal.
\end{lemma}
\begin{proof}
If $\mathfrak{P}$ lies over $p$, let $F$ be its decomposition field. Because $p$ does not split completely, $F$ is a proper subfield of $K$ --- in fact, one of the earlier fields in the Weber tower --- and thus is known to have class number $1$, as noted in the introduction. Let $\mathfrak p=\mathfrak P\cap\mathcal O_F$; it must be principal. Because $p$ is unramified and $\mathfrak P$ is the unique prime above $\mathfrak p$, 
$$\mathfrak p\mathcal O_K=\mathfrak P,$$
and thus $\mathfrak P$ is also principal.
\end{proof}

The checks are ordered so if a prime ideal is proven principal because all other primes in the factorization of a composite ideal are known to be principal, those other primes have already been proven principal.

There are $16{,}525$ certificates in total, including certificates for supporting ideals needed to establish principality for primes above some of our $15{,}900$ primes used in the Friedman calculation. Some of the norms of those supporting ideals exceed $1.2\times 10^8$. The certificates allow checking the principality arguments without repeating the original search.

For the $127$ nontrivial even characters modulo $512$, we evaluate $L(1,\chi^*)$ with interval arithmetic, using FLINT \cite{FT24} and Arb \cite{J17}. From their product, we get $r_K<0.142$. Substituting into the analytic class number formula gives $h_KR_K<7.92\times 10^{114}$.

We compute the values of $g$ needed in the paper with Arb integration.
To evaluate $G_M$, we set $c=0.401605$ and use Arb for rigorous numerical integration for $0\le t\le 8$. We bound the tail $t\ge 8$ using the gamma recurrence and Euler's integral:
$$|\Gamma(c+it)|\le \frac{\Gamma(c+8)}{t^8}, \qquad t\ge8.$$ We also use the bounds
$$|E(c+it)|\le E(c),\qquad |4(c+it)-1|\le(4c+3)t,\qquad t\ge8.$$
Combining, we get a constant times $t^{-1023}$. By integrating these bounds, we control the tail error and show
$G_M>1.981\times 10^{105}$.

\bibliographystyle{plain}
\bibliography{references}

\end{document}